\documentclass[sn-mathphys,Numbered]{sn-jnl}
\usepackage{amssymb,amsmath,amsxtra,amsthm,latexsym,amsfonts}
\usepackage{mathrsfs}%
\usepackage[title]{appendix}%
\usepackage[mathscr]{eucal}
\usepackage{color}
\usepackage{graphicx}%
\usepackage{multirow}%
\usepackage{amsmath,amssymb,amsfonts}%
\usepackage{amsthm}%
\usepackage{mathrsfs}%
\usepackage[title]{appendix}%
\usepackage{xcolor}%
\usepackage{textcomp}%
\usepackage{manyfoot}%
\usepackage{booktabs}%
\usepackage{algorithm}%
\usepackage{algorithmicx}%
\usepackage{algpseudocode}%
\usepackage{listings}%

\newtheorem{theorem}{Theorem}[section]
\newtheorem{lemma}[theorem]{Lemma}%[section]
\theoremstyle{definition}

\newtheorem{remark}[theorem]{Remark}%[section]
\DeclareMathOperator{\meas}{meas}
\DeclareMathOperator{\supp}{supp}

\numberwithin{equation}{section}

\begin{document}

\title[Norm decay rates \ldots]{$(L^p-L^{p'})$-norm decay rate of the Fourier oscillatory integral operators for a class of nonsmooth phases}

\author[1]{\fnm{Pham} \sur{Tuan Anh}}\email{anhpt1@utc.edu.vn}

\author[2]{\fnm{Vu} \sur{Nhat Huy}}\email{nhat\_huy85@yahoo.com}

\author*[3]{\fnm{Nguyen} \sur{Minh Tuan}}\email{nguyentuan@vnu.edu.vn}
\equalcont{These authors contributed equally to this work.}

\affil[1]{\orgdiv{Dept. of Math. Analysis and Data Science}, \orgname{University of Transport and Communications}, \orgaddress{\street{3 Cau Giay str., Lang ward}, \city{Ha Noi}, \postcode{10000},  \country{Viet Nam}\\ Orcid ID: 0009-0003-7672-3926}}

\affil[2]{\orgdiv{Dept. of Math.}, \orgname{VNU University of Science}, \orgaddress{\street{334 Nguyen Trai str., Thanh Xuan dist.}, \city{Ha Noi}, \postcode{10000}, \country{Viet Nam}\\ Orcid ID: 0000-0002-4293-5440}}

\affil*[3]{\orgdiv{Dept. of Math.}, \orgname{VNU University of Education}, \orgaddress{\street{G7 Build., 144 Xuan Thuy rd., Cau Giay dist.}, \city{Ha Noi}, \postcode{10000}, \country{Viet Nam}\\  Orcid ID: 0000-0002-5761-4041}}


\abstract{This paper establishes sharp $(L^p-L^{p'})$-norm decay rates for Fourier oscillatory integral operators whose phase is a class of \textbf{nonsmooth} functions. Our method differs from the one used for smooth phases. Namely, we use a simple $2^{-\ell}$-decomposition along the zero curves of $S_{xy}^{''}(x, y)$; we prove an operator Corput lemma that is suitable for nonsmooth phases; and we choose Cauchy-type upper and lower bounds of the moduli of  roots of the associated polynomial, so that no further decomposition is needed (Step 2  p. \pageref{step-2}). This approach can be applied for other nonsmooth phases, and for those whose differentiability in variables $x$ and $y$ is asymmetric.} 


\maketitle
    
\section{Motivation and statements of the results}
\subsection{Motivation}
This paper presents an approach to sharp $L^p$-norm decay rates for the Fourier oscillatory integral operators with a class of nonsmooth phase functions. It is motivated  by the works of Phong and Stein \cite{phong-stein92,phong-stein94}, Greenblatt \cite{green}, and Shi and Yan \cite{shi-yan}. More precisely, Phong and Stein began the study of the sharp $L^2$-norm decay rates for degenerate phases by considering homogeneous polynomial phases. Greenblatt treated general smooth phases, which essentially completed the proof of the sharp $L^2$-norm decay rates for such operators. Shi and Yan returned to real-valued homogeneous polynomial phases, now for $L^p$-norm estimates.\\
Throughout, $C$ denotes a generic positive constant that depends only on the parameters shown explicitly and may change from line to line. We write $A\lesssim B$ if $A\le C.B$ for such a constant. 

We consider the Fourier oscillatory integral operator
\begin{equation}\label{oper-T-lambda}
(\mathbb{T}_\lambda {f}) (x)=\int_{\mathbb{R}} e^{i \lambda S(x,y)}\psi (x,y) {f} (y) dy,
\end{equation}
where $S(x, y)$ is a real-valued  phase function, $\psi(x, y)$ is a compactly supported smooth amplitude, and $\lambda$ is a large parameter. The estimate $\Vert\mathbb{T}_\lambda\Vert_2\lesssim 1$ holds uniformly in  $\lambda\in\mathbb{R}$ but is the crudest possible. The problem is to find the optimal $L^2$-norm decay rates of $\Vert\mathbb{T}_\lambda\Vert_2$ as $|\lambda|\to\infty$. The main sharp $L^2$ results are the following. 
\begin{enumerate}
\item H\"{o}rmander \cite{hor0} proved $\Vert\mathbb{T}_\lambda\Vert_2\lesssim|\lambda|^{-1/2}$, as $|\lambda|\to\infty,$ for non-degenerate smooth phases, that is, $S_{xy}^{''}(x, y)\ne 0$ on $\supp(\psi)$. 
\item  Varchenko \cite{varchenko} studied the decay of Fourier oscillatory integrals with analytic phases. This is the starting point for the study of degenerate phases, for which
\begin{equation}\label{singular-curve}
\Gamma:=\{S_{xy}^{''}(x, y)=0\}\cap\;\supp(\psi)\ne\emptyset.
\end{equation}
\item For real-valued homogeneous polynomials
\begin{equation*}
S(x, y)=\sum_{\ell=0}^{n}a_{\ell}x^{n-\ell}y^{\ell},
\end{equation*}
Phong and Stein \cite{phong-stein92} gave the sharp $L^2$ decay rate, and in \cite{phong-stein94} a necessary and sufficient condition for $\Vert\mathbb{T}_{\lambda} \Vert_2 \lesssim|\lambda|^{-1/n}$. In \cite{phong-stein97} they obtained the sharp rate for analytic phases of two real variables. 
\item Rychkov \cite{rychkov1,rychkov2} extended \cite{phong-stein97} to $C^{\infty}$ phases, leaving some exceptional cases for which the estimates were not optimized. 
\item Greenblatt \cite{green} accurately completed the extension to $C^{\infty}$ phases, including the cases left  in \cite{rychkov1}.
\item For related papers we refer the reader to \cite{carbery99,comech,christ,parissis,seeger,shi-yan,stein-book,varchenko,wright}.
\end{enumerate}
These results have the following limitations.
\begin{enumerate}
\item For general smooth phases, the sharp $L^2$ rate is established only on a sufficiently small neighbourhood of point $(x_0, y_0)\in\supp(\psi)$, under the additional assumption 
\begin{equation}\label{non-smooth}
\dfrac{\partial^{\alpha+\beta}S}{\partial x^{\alpha}\partial^{\beta}y}(x_0, y_0)\ne 0\quad\textup{for some }\;\;(\alpha, \beta)\in\mathbb{N}^2, \alpha, \beta\ge 1
\end{equation}
(see \cite[Theorem 1. 1]{green}, and also \cite[Theorem 1. 1]{rychkov1}). The estimates are therefore local. Without loss of generality, for \eqref{non-smooth} one let $(x_0, y_0)=(0, 0)$. By \eqref{non-smooth} and the smoothness of $S(x, y)$, 
\begin{equation}\label{local-aspect}
\dfrac{\partial^{\alpha+\beta}S}{\partial x^{\alpha}\partial^{\beta}y}(x, y)\ne 0\quad\textup{for all $(x, y)$ near }\;(0, 0).
\end{equation}
So $S(x, y)$ cannot be flat near the origin.\\
 Generally speaking, the phase $S(x, y)$ may not be flat near any point of $\supp(\psi).$
\item There is a lack of paper for non-smooth phases. We consider the following typical example. Let $\supp(\psi)\equiv[-1, 1]^2$, and let $S(x, y)$ be  smooth except for the origin, i.e. the function $S(x, y)$ is smooth on the punctured square. Despite this fact, the globally sharp norm decay rate cannot be derived from the previously published results. Indeed, sine $S(x, y)$ is smooth on the open set $(-1, 1)^2\setminus(0, 0)$, we are able to have the sharp norm decay rate on some neighborhood of each point 
$$(x, y)\in(-1, 1)^2\setminus(0, 0)\quad\textup{(under an assumption like \eqref{local-aspect}).}$$
Letting $(x, y)$ run over the domain $(-1, 1)^2\setminus(0, 0)$, in general, we obtain an infinite family of  neighborhoods which covers $(-1, 1)^2\setminus(0, 0)$. So, we also have the infinitely many local norm decay rates of $\mathbb{T}_\lambda$. Unfortunately, the infimum of the such infinitely many numbers for the global rate on $\supp(\psi)$ usually is an unexpected rate.
\item Only the works \cite{phong-stein92,phong-stein94,shi-yan} that give the global decay rates, that are valid on the whole of $\supp(\psi)$.
\item Dyadic $(2^{-p}\times 2^{-q})$-decompositions of the integration domain, the Cotlar-Stein lemma, and oscillatory estimate lemmas for Fourier oscillatory integral operators are the standard tools for studying the singularities of such operators. By this way, the symmetry of the differentiability of  variables in the phase functions are always assumed. 
\end{enumerate}

 This paper gives sharp $L^p$-norm decay rates of $\mathbb{T}_\lambda$ for a class of nonsmooth homogeneous-type Puiseux polynomial phases, and the estimates are uniform/global on $\supp(\psi)$. The paper has three sections and organized as follows.\\
 In Subsection \ref{formulat} we formulate two theorems: Theorem \ref{main-theo} concerns $(L^p\to L^2)$-norm estimates with $1\le p\le 2$, and Theorem \ref{theorem-2} gives $(L^p\to L^{p'})$-norm estimates for
$$1\leq p \leq 2 \leq p',\quad\textup{with }\;\; 1/p+1/p'\ge 1.$$
Section \ref{section-2} contains the proof of Theorem \ref{main-theo}, and Theorem \ref{theorem-2} follows from Theorem \ref{main-theo} by the Riesz-Thorin interpolation theorem. Section \ref{concluding} discusses the key points of the approach, and proposes three natural problems for further study. 

\subsection{Formulation of the theorems}\label{formulat}
\begin{theorem}\label{main-theo}
Let $1\leq p \leq 2$. For two positive real numbers $d_1 , N\geq 1$ and some integer $ d_2 \in \mathbb{N}$ given, consider the real-valued  Puiseux polynomial of the form
\begin{equation}\label{S-x-d-y}
S(x, y):=\sum_{\ell=j}^{k} a_\ell |y|^{N-\ell d_1}x^{\ell d_2},
\end{equation}
where
$$j, k \in \mathbb{N},\;\; 1\leq j \leq k \leq\dfrac{N-1}{d_1} \;\;\textit{ and }\;\; a_ja_k\ne 0.$$
Assume that
$$j < \frac{N p}{p d_1 + (2p-2) d_2} < k.$$
Then, the operator $\mathbb{T}_\lambda$ in \eqref{oper-T-lambda} with the phase $S(x, y)$ given by \eqref{S-x-d-y} can be extended an $(L^p\to L^2)$-bounded operator with norm
\begin{align}\label{main1}
\| \mathbb{T}_\lambda\|_{L^p \to L^2}\lesssim |\lambda|^{-\delta/2},
\end{align}
where
$$\delta= \frac{d_1 }{N d_2 } + \frac{2p-2 }{N p }.$$
The estimate \eqref{main1} is sharp in the sense that if   $\psi$ is not zero at the origin, then  
$$\| \mathbb{T}_\lambda\|_{L^p \to L^2} \gtrsim  |\lambda|^{-\delta/2}\;\;\textit{ as }\;\; |\lambda| \to \infty.$$
\end{theorem}
\bigskip

\begin{remark}In general case, $S(x, y)$ in \eqref{S-x-d-y} is not differaltiable at any points of the axes $0x, 0y\in\mathbb{R}^2$ 
%$$\supp(\psi)\setminus\{(0, a), (b, 0): a, b\in\mathbb{R}\},$$
because the number $N-\ell d_1$ might be not an integer. However, the result of Theorem \ref{main-theo} still becomes that of Theorem 1 in \cite{phong-stein94} when $d_1= d_2=1$, since one can remove the absolute signs of $y$.
\end{remark}
\bigskip

\begin{theorem}\label{theorem-2}
Let $1\leq p \leq 2 \leq p'$ with 
$$\dfrac{1}{p}+\dfrac{1}{p'} \geq 1.$$
Assume that
$$j < \frac{N p}{p d_1 + (p-1) p' d_2} < k.$$
Then, the operator $\mathbb{T}_\lambda$ in \eqref{oper-T-lambda} with the phase \eqref{S-x-d-y} is $(L^p-L^{p'})$-bounded with norm
\begin{align}\label{main2}
\| \mathbb{T}_\lambda\|_{L^p \to L^{p'}}\lesssim |\lambda|^{-\delta/2},
\end{align}
where
$$\delta= \frac{2 d_1 }{N d_2 p' } + \frac{2p-2 }{N p }.$$
The result \eqref{main2} is exact in the sense that if   $\psi$ is not zero at the origin, then  
$$\| \mathbb{T}_\lambda\|_{L^p \to L^{p'}}\gtrsim  |\lambda|^{-\delta/2}\;\;\textit{ as }\;\; |\lambda| \to \infty.$$
\end{theorem}

\begin{remark} When $d_1, d_2, N$ are positive integers Theorem \ref{theorem-2} gives the sharp rate for the phase function $S(x^{m_1}, y^{m_2})$ in Theorem 1.2 of \cite{shi-yan}.
\end{remark}

\section{Proofs of the theorems}\label{section-2}
\subsection{Elementary tools}
Let us recall a version of the van de Corput lemma, which is applied in the estimates of the Fourier oscillatory integrals.
\begin{lemma}[van de Corput, see \cite{carbery99,stein-book}]\label{corput-lem} Let $k$ be a positive integer, ${g}\in C^k[a, b], {h}\in C^1[a, b]$, and let $|{g}^{(k)}|\ge \mu$ on $[a, b]$ for some $\mu >0$. If $k=1$, assume additionally that ${g}'$ is monotonic on $[a, b]$. Then
\begin{equation*}
\Big|\int_a^b e^{i\lambda {g}(t)}{h}(t)dt\Big|\lesssim(\lambda\mu)^{-1/k}\Big(\Vert{h}\Vert_{L^{\infty}}+\Vert{h}'\Vert_{L^1}\Big).
\end{equation*}
\end{lemma}

\begin{lemma}[see \cite{anh-huy-tuan-1}]\label{arit-ineq} For real numbers $m, n \geq 1$, the following inequalities hold
{\allowdisplaybreaks
\begin{align}
&|x-y|^m\le |x^m-y^m|,\quad 2\big(\frac{x+y}{2}\big)^m\le x^m+y^m\le(x+y)^m;\label{arit-ineq-1}\\[10pt]
&2^{-m}|x-y|(x+y)^{m-1} \le |x^m-y^m|\le 2^m|x-y|(x+y)^{m-1};\label{arit-ineq-2}\\[10pt]
&2^{-(m+n)}(x+y)^{m-n}\le\dfrac{|x^m-y^m|}{|x^n-y^n|}\le 2^{m+n}(x+y)^{m-n},\label{arit-ineq-3}
\end{align}}
for all $x, y\in(0, 1)$.
\end{lemma}

For a function $K(x, y)$ of two variables we write $K_x(y):=K(x, y)$ which is a function of one variable $y$ with the parameter $x$. In the same definition, we write $K_y(x):=K(x, y)$.
\begin{lemma}[Young's inequality, see \cite{halmos}]\label{lemma1}
Let $1\leq p, q, r \leq \infty $ which together satisfy
$$\frac{1}{r}=\frac{1}{p} + \frac{1}{q} -1.$$
Let $K(x, y)$ be a function with the assumptions $K_x, K_y\in L^q(\mathbb{R})$ for every $x, y\in\mathbb{R}.$ Consider the integral operator
$$T f(x) = \int_{\mathbb{R}} K(x,y) f(y) dy.$$
Then $T$ is a bounded operator from $L^p(\mathbb{R})$ into $L^r(\mathbb{R})$ with the following estimate
$$\| Tf\|_r \leq C_{K,q}\|f\|_p,$$
where
$$C_{K,q}:=\max \Big\{ \sup_{x\in \mathbb{R}}\|K_x(y)\|_{q};\;\; \sup_{y\in \mathbb{R}}\|K_y(x)\|_{q}\Big\}<\infty.$$
\end{lemma}

Let $\mathbb{T}_{\lambda}^{*}$ stand for the transpose of $\mathbb{T}_{\lambda}$ given in \eqref{oper-T-lambda}. Then
$$(\mathbb{T}_{\lambda}^{*}h)(u)=\int_{\mathbb{R}}e^{-\lambda iS(z, u)}\overline{\psi(z, u)}h(z)dz.$$
Moreover, the kernel $K_{\lambda}(x, y)$ of $\mathbb{T}_{\lambda}^{*}\mathbb{T}_{\lambda}$ is given by
$$K_{\lambda}(x, y)=\int_{\mathbb{R}}e^{i\lambda(S(z, x)-S(z, y))}\psi(z, x)\overline{\psi}(z, y)dz.$$

\begin{lemma}\label{lemma2}
Let $1\leq p \leq 2$, and let $\frac{1}{r}+\frac{1}{p}=1$. Assume that
$$\mathbb{T}_{\lambda}^*\mathbb{T}_{\lambda}{f}(x)= \int_{\mathbb{R}} K(x,y) f(y) dy.$$
For $q:=r/2$ let write
$$C_{K,q}:=\max \Big\{ \sup_{x\in \mathbb{R}}\|K_x(y)\|_{q};\;\; \sup_{y\in \mathbb{R}}\|K_y(x)\|_{q}\Big\}<\infty.$$
If ${f}\in L^p(\mathbb{R})$, then
\begin{equation}\label{equlem2.1}%
\|\mathbb{T}_{\lambda} {f}\|_2^2 \leq \|{\mathbb{T}_{\lambda}^*} \mathbb{T}_{\lambda}{f} \|_{r}\|{f} \|_p\le C_{K,q}\|{f} \|_p^2.
\end{equation}
Consequently, $\mathbb{T}_{\lambda}$ defines a bounded operator from $L^p(\mathbb{R})$ to $L^2(\mathbb{R})$ with norm
$$\|\mathbb{T}_{\lambda} {f}\|_{L^p \to L^2}\le (C_{K,q})^{1/2}.$$
\end{lemma}

\begin{proof}Since $1\leq p\leq 2$ we have
\begin{equation*}
1\leq q, r\leq \infty,\quad\dfrac{1}{r} + \dfrac{1}{p}=1,\quad\dfrac{1}{r}=\dfrac{1}{p} +\dfrac{1}{q}-1.
\end{equation*}
Let $f\in L^p(\mathbb{R})$. By changing variables and applying the H\"{o}lder inequality with $1/r + 1/p=1$, we have
{\allowdisplaybreaks
\begin{align*}
\int_{\mathbb{R}} \mathbb{T}_{\lambda} {f}(x) \overline{\mathbb{T}_{\lambda} {f}(x)} dx &= \int_{\mathbb{R}} \Big(\int_{\mathbb{R}} e^{i \lambda S(x,y)} \psi (x,y) {f} (y) dy\Big) \overline{\mathbb{T}_{\lambda} {f}(x)} dx\\
&=\int_{\mathbb{R}} \Big(\int_{\mathbb{R}} e^{i \lambda S(x,y)} \psi (x,y) \overline{\mathbb{T}_{\lambda} {f}(x)}dx\Big) {f} (y) dy\\
&=\int_{\mathbb{R}} \overline{\mathbb{T}_{\lambda}^* \mathbb{T}_{\lambda} {f} (y)} {f} (y) dy\le \|{f} \|_p \|{\mathbb{T}_{\lambda}^*} \mathbb{T}_{\lambda} {f} \|_{r}.
\end{align*}}
Therefore,
\begin{equation}\label{a23}
\|\mathbb{T}_{\lambda} {f}\|_2^2 \leq \|{\mathbb{T}_{\lambda}^*} \mathbb{T}_{\lambda} {f} \|_{r}\|{f} \|_p .
\end{equation}
Since the smooth function $\psi(x, y)$ has a compact support we deduce that $K(x, y)$ satisfies the assumption in Lemma \ref{lemma1}. In view of Lemma \ref{lemma1} and the identity $\frac{1}{r}=\frac{1}{p}+\frac{1}{q}-1$, we obtain
\begin{equation}\label{a24}
\|{\mathbb{T}_{\lambda}^*} \mathbb{T}_{\lambda} {f} \|_{r}\leq C_{K,q}\|{f}\|_p.
\end{equation}
Combining \eqref{a23} and \eqref{a24} we get the estimate \eqref{equlem2.1}. Lemma \ref{lemma2} is proved.
\end{proof}

Lemma \ref{aadap-corput-j} is an oscillatory estimate one for $\Vert\mathbb{T}_{\lambda}\Vert_{L^p\to L^2}$.
\begin{lemma}[oscillatory estimate]\label{aadap-corput-j}For four real numbers $0<a<b$ and $d_1, d_2\ge 1$ given, and for some integer $\ell \in \mathbb{Z}$, denote
\begin{equation*}
\Omega:=\Big\{(x, y)\in\mathbb{R}^2_{+}: a y^{d_1} \leq x^{d_2} <b y^{d_1}, 2^{-\ell} \leq x^{d_2}-a y^{d_1} <2^{-\ell+1}\Big\}.
\end{equation*}
Consider the Fourier oscillatory integral operator
\begin{equation}\label{T-osc-lem}
(\mathbb{T}{f}) (x):=\int_{\mathbb{R}} e^{i \lambda S(x,y)}\psi (x,y)\boldsymbol{1}_{\Omega}(x, y) {f} (y) dy,
\end{equation}
where $\boldsymbol{1}_{\Omega}(x, y)$ stands for the indicator function of $\Omega.$ Assume that
\begin{enumerate}
\item[{\rm (1)}]$\psi$ is a compactly supported smooth function with $\supp(\psi)\subset[0, 1]^2;$
\item[{\rm (2)}]$S(x, y)$ is of the form \eqref{S-x-d-y};
\item[{\rm (3)}]$\varepsilon$ is an arbitrary non-negative real number;
\item[{\rm (4)}] $|S^{''}_{xy}(x, y)|\ge\mu>0$ {on $\Omega$.}
\end{enumerate}
Then $\mathbb{T}$ is an $(L^p \to L^2)$-bounded operator with norm
\begin{equation}\label{oscillatory-esti}
\Vert\mathbb{T} \Vert_{L^p \to L^2}\le C \big[(\lambda\mu)^{\frac{1}{q (\varepsilon+1)}}2^{\frac{\ell (\varepsilon d_2 + d_1 (q\varepsilon + q-1))}{d_1d_2 q (\varepsilon+1)}}\big]^{-1/2},
\end{equation}
where 
$$q=\dfrac{p}{2p-2},$$  
and $C$ is a constant depended on $a, b,\varepsilon, S(x, y), \psi(x, y)$ only, and it is independent of $\ell, \lambda, \mu$.
\end{lemma}

\begin{remark} a) Lemma \ref{aadap-corput-j} can be applied to other nonsmooth phases and to phases with asymmetric regularity in $x$ and $y$. Indeed, unlike \cite[Lemma 3.2]{green}, \cite[the lemma in p. 110]{phong-stein97}, \cite[Lemma 2.3]{rychkov2}), Lemma \ref{aadap-corput-j} requires no upper bound on  $|S^{''}_{xy}(x, y)|$. In general case, there does not exist a finite upper bound for nonsmooth functions.\\
b) When $p=2$ and $\varepsilon=0$ we retrieve the corresponding estimates in \cite{green,phong-stein94,rychkov1}.
\end{remark}

\begin{proof}We note that there is no upper bound requirement of $|S^{''}_{xy}(x, y)|$ in the assumption (4). This is important because there does not exist a uniformly upper bound for the considered phase functions (see the oscillatory estimate lemmas in \cite{green}, \cite{phong-stein97}, \cite{rychkov2}). The kernel of $\mathbb{T}^*\mathbb{T} $ is given by
$$K(x,y)=\int_{\mathbb{R}} e^{i \lambda[S(z, x) - S(z, y)]} \psi (z, x) \overline{\psi} (z, y)\boldsymbol{1}_{\Omega}(z, x)\boldsymbol{1}_{\Omega}(z, y)dz.$$
If $\boldsymbol{1}_{\Omega}(z, x)\boldsymbol{1}_{\Omega}(z, y) \ne 0$ then
\begin{align*}
&2^{-\ell} \leq z^{d_2} - a x^{d_1} < 2^{-\ell +1},\\
&2^{-\ell} \leq z^{d_2} -a y^{d_1} < 2^{-\ell +1}.
\end{align*}
This follows $a|x^{d_1} - y^{d_1}|\le 2^{-\ell}$. By the inequalities \eqref{arit-ineq-1} in Lemma \ref{arit-ineq}, we have
\begin{align}
&|x-y|\le (2^{-\ell}/a)^{1/d_1}\lesssim 2^{-\ell/d_1}\notag\\
&|x-y|^{\varepsilon}\lesssim 2^{-\ell\varepsilon/d_1}\quad\textup{for any }\; \varepsilon\ge 0.\label{ax-y-j}
\end{align}
Therefore,
$$|S_z'(z, x) - S_z'(z, y)|=|x-y||S''_{z \xi }(z, \xi )|\ge\mu|x-y|\gtrsim \mu 2^{\ell\varepsilon/d_1}|x-y|^{1+\varepsilon},$$
where $\xi\in(x, y)$. We note that the polynomial $S_z'(z, x) - S_z'(z, y)$ in $z$ (with $x\ne y$) is monotone on at most $(k-1)$ intervals. Moreover, the upper bound\; $(k-1)$ is uniformly for all $x\ne y$. In view of Lemma \ref{corput-lem} we have
$$|K (x,y)| \lesssim\big[\lambda\mu 2^{\ell\varepsilon/d_1}|x-y|^{\varepsilon+1}\big]^{-1} \text{ for all } x \ne y.$$
On the other hand, we put
$$H(z):=e^{i \lambda[S(z, x) - S(z, y)]} \psi (z, x) \overline{\psi} (z, y)\boldsymbol{1}_{\Omega}(z, x)\boldsymbol{1}_{\Omega}(z, y).$$
Then
\begin{equation*}
|H(z)|\lesssim 1,\quad \meas\big[\supp_{z}(H(z))\big]\lesssim 2^{-\ell/d_2}.
\end{equation*}
The above estimates are also uniformly with respect to $x, y\in(0, 1)$. This applies 
$$|K (x,y)| \lesssim 2^{-\ell/d_2}.$$
 Hence,
$$|K (x,y)| \lesssim \min\Big\{\big[\lambda\mu 2^{\ell\varepsilon/d_1}|x-y|^{\varepsilon+1}\big]^{-1}, 2^{-\ell/ d_2}\Big\} \text{ for all } x \ne y.$$
Optimizing the above estimate we find out the number
$$\alpha:=\big[(\lambda\mu)^{\frac{1}{(\varepsilon+1)}}2^{\frac{\ell(\varepsilon  d_2- d_1)}{d_1 d_2 (\varepsilon+1)}}\big]^{-1}.$$
By simple computation we receive
{\allowdisplaybreaks
\begin{align*}
\int_{\mathbb{R}}|K (x,y)|^q dy&\lesssim \int_{0}^{\alpha} 2^{-\ell q/d_2}du + \int_{\alpha}^{\infty}\frac{du}{(\lambda\mu 2^{\ell\varepsilon/d_1}u^{\varepsilon+1})^q}\\
&\lesssim 2^{-\ell q/d_2} \alpha + \frac{1}{(\lambda\mu 2^{\ell\varepsilon/d_1})^q\alpha^{q\varepsilon + q-1}}\lesssim\big[(\lambda\mu)^{\frac{1}{(\varepsilon+1)}}2^{\frac{\ell (\varepsilon d_2+ d_1 (q\varepsilon + q-1 ))}{d_1 d_2 (\varepsilon+1)}}\big]^{-1}.
\end{align*}}
In particular, by Lemma \ref{lemma2} we have
$$\Vert\mathbb{T}\Vert_{L^p \to L^2} \lesssim \big[(\lambda\mu)^{\frac{1}{q (\varepsilon+1)}} 2^{\frac{\ell (\varepsilon d_2 + d_1 (q\varepsilon + q-1))}{d_1d_2 q (\varepsilon+1)}}\big]^{-1/2}.$$
The lemma is proved.
\end{proof}

\subsection{Proof of Theorem \ref{main-theo} }\label{proof-theo-1}
We shall prove the theorem.  It suffices to consider $\lambda>0$. The proof of Theorem  \ref{main-theo} has three steps.
\medskip

\noindent$\bullet$\;{\bf Step 1: Decompositions. }The center of this step is a $2^{-\ell}$-decompositions concentrated along the zero curves of $\partial^2S/\partial x\partial y$. Firstly, one usually assume $\supp(\psi)\subset\mathbb{Q}:=[-1, 1]^2$. We now split the operator $\mathbb{T}_{\lambda}$ as
\begin{equation}\label{decom-1}
\mathbb{T}_{\lambda}=\mathbb{T}_{\lambda}^{++}+\mathbb{T}_{\lambda}^{+-}+\mathbb{T}_{\lambda}^{--}+\mathbb{T}_{\lambda}^{-+},
\end{equation}
where each of $\mathbb{T}_{\lambda}^{\pm\pm}$ refers to the quadrant defined by the specific sign $x$ and $y.$ It is sufficiently to establish the desired estimate for $\mathbb{T}_{\lambda}^{++}$, as the others can be proved similarly. For simplify, we will drop the subscript $\lambda$ and superscript $++$ there, and henceforth denote $\mathbb{T}_{\lambda}^{++}$ by simply $\mathbb{T}$. Put $\mathcal{J}(x):=S''_{xy}(x^{1/d_2}, 1)$, which is a polynomial in $x$. Suppose
\begin{equation}\label{factor-p-k}
\mathcal{J}(x):=\sum_{\ell=j}^{k} {h_\ell x^{\ell-1}=h_k x^{j-1}}\prod_{\gamma=1}^{r}(x-\delta_{\gamma})^{m_\gamma}\times\prod_{\gamma=r+1}^{M}(x-b_{\gamma}),
\end{equation}
where $0<\delta_1<\delta_2 <\ldots<\delta_r$ are the distinct positive real roots of $\mathcal{J}(x)$ with the corresponding multiplicities $m_\gamma\ge 1$, and each of $b_{r+1}, b_{r+2},\ldots, b_{M}$ is either \textit{really complex root or negative real root, i.e., either $\Im(b_{\ell})\ne 0$ or $b_{\ell}<0$ for $\ell=r+1,\ldots, M$}. By the factorization \eqref{factor-p-k} it yields
\begin{equation}\label{factor-S}
S''_{xy}(x, y)= {y^{N-k d_1 -1}x^{jd_2-1}}\left[\prod_{\gamma=1}^{r}(x^{d_2}- \delta_{\gamma}y^{d_1})^{m_{\gamma}}\right]\Big(Q(x^{d_2}, y^{d_1})\Big),
\end{equation}
where
\begin{equation}\label{factor-S-2}
Q(x^{d_2}, y^{d_1})= h_k \prod_{\gamma=r+1}^{M}(x^{d_2}- b_{\gamma}y^{d_1}),\quad\textup{and }\;\; M+\sum_{\gamma=1}^{r}m_{\gamma} = k- j.
\end{equation}
Due to \eqref{factor-S-2} we have
\begin{equation}\label{factor-Q}
|Q(x^{d_2}, y^{d_1})|\gtrsim x^{d_2 M}>0 \quad\textup{for all }\; x,y\in(0, 1).
\end{equation}
We shall decompose the domain concerning with the square brackets of \eqref{factor-S}. By the assumption 
$$h_jh_k=jd_2(N-jd_1)kd_2(N-kd_1)a_ja_k\ne 0,$$
we can set
{\allowdisplaybreaks
\begin{align}
&\delta_{*}:= \dfrac{1}{8^{N}(4N)! \max\limits_{j\le\ell\le k}(1+ |h_\ell/h_j|)}<1,\label{upp-low-bound1}\\
&\delta^{*}:= 8^{N}(4N)! \max_{j\le\ell\le k}(1+ |h_\ell/h_k|) > 2,\label{upp-low-bound}
\end{align}}
\noindent\!which are Cauchy's upper and lower bounds of the absolute values of all nonzero roots of $\mathcal{J}(x)$. Actually, the above bounds are chosen to be larger and smaller than the Cauchy's original bounds by scaling the factors $(8^N (4N)!)^{\pm 1}$ (see \cite{polya}). Then 
$$2 \delta_{*} \le \delta_1<\delta_2<\ldots<\delta_r\le \delta^{*}/2.$$
 We divide $\mathbb{Q}_{++}$ into three "main sectors":
{\allowdisplaybreaks
\begin{align}
&\mathcal{Q}_1:= \Big\{ (x,y) \in \mathbb{Q}_{++}: \delta_{*} y^{d_1} \leq x^{d_2} < \delta^{*} y^{d_1}\Big\},\notag\\[10pt]
&\mathcal{Q}_2:= \Big\{ (x,y) \in \mathbb{Q}_{++}: x^{d_2} \geq \delta^{*} y^{d_1}\Big\},\label{decom-2}\\[10pt]
&\mathcal{Q}_3:= \Big\{ (x,y) \in \mathbb{Q}_{++}: x^{d_2} <\delta_{*} y^{d_1}\Big\}.\notag
\end{align}}
It is noted that the proof of the norm decay rate of $\mathbb{T}$ for the domains $\mathcal{Q}_2, \mathcal{Q}_3$ and that for $\mathcal{Q}_1$ are distinctly different. Indeed, $\mathcal{Q}_1$ needs further decompositions. Namely, we divide $\mathcal{Q}_1$ into $2r$ subsectors:
{\allowdisplaybreaks
\begin{align}
&\Omega_1=\Big\{ (x,y)\in \mathcal{Q}_1: \delta_{*} y^{d_1} \leq x^{d_2} < \delta_1 y^{d_1}\Big\},\notag\\
&\Omega_2=\Big\{ (x,y)\in \mathcal{Q}_1: \delta_1 y^{d_1} \leq x^{d_2} < \frac{\delta_1+ \delta_{2}}{2} y^{d_1}\Big\},\notag\\
&\ldots\qquad\ldots\qquad\ldots\qquad\ldots\qquad\ldots\qquad\ldots\notag\\
&\Omega_{2\nu}=\Big\{ (x,y)\in \mathcal{Q}_1: \delta_{\nu}y^{d_1} \leq x^{d_2} < \frac{\delta_{\nu}+ \delta_{\nu+1}}{2} y^{d_1}\Big\},\label{decom-3a}\\
&\Omega_{2\nu+1}=\Big\{ (x,y)\in \mathcal{Q}_1: \frac{\delta_{\nu}+ \delta_{\nu+1}}{2}y^{d_1} \leq x^{d_2} < \delta_{\nu+1}y^{d_1}\Big\},\label{decom-3b}\\
&\ldots\qquad\ldots\qquad\ldots\qquad\ldots\qquad\ldots\qquad\ldots\notag\\
&\Omega_{2r-1}=\Big\{ (x,y)\in \mathcal{Q}_1: \frac{\delta_{r-1}+ \delta_{r}}{2} y^{d_1} \leq x^{d_2} < \delta_r y^{d_1}\Big\},\notag\\
&\Omega_{2r}=\Big\{ (x,y)\in \mathcal{Q}_1: \delta_{r}y^{d_1} \leq x^{d_2} < \delta^{*} y^{d_1} \Big\}.\notag
\end{align}}
In what follows, let $\lfloor x\rfloor$ denote the greatest integer less than or equal to $x\in\mathbb{R}$. We now introduce the further decomposition for $\{ \Omega_{\nu}\}_{\nu=1}^{2r}$ as follows
{\allowdisplaybreaks
\begin{align}
&\mathcal{O}_{2\nu, \ell}:=\Big\{(x,y)\in\Omega_{2\nu}: 2^{-\ell} \leq |x^{d_2} - \delta_{\nu}y^{d_1}|< 2^{-\ell +1}\Big\},\label{decom-4a}\\
&\mathcal{O}_{2\nu+1, \ell}:=\Big\{(x,y)\in\Omega_{2\nu+1}: 2^{-\ell} \leq |x^{d_2} - \delta_{\nu+1}y^{d_1}|< 2^{-\ell +1}\Big\},\label{decom-4b}
\end{align}}
where 
$$\ell= -\left\lfloor \log \delta^{*}\right\rfloor -1, -\left\lfloor \log \delta^{*}\right\rfloor, -\left\lfloor \log \delta^{*}\right\rfloor + 1,\ldots.$$

Observe that $\mathcal{O}_{\nu,\ell}$ is a trapezoid with two sides paralleling to the zero-point line $y=\delta_{\gamma}x$ (of $S''_{xy}(x, y) )$. Due to the above decompositions we have
{\allowdisplaybreaks
\begin{align}
&\mathbb{T}=\mathbb{T}_{1}+\mathbb{T}_{2}+\mathbb{T}_{3};\label{T-1-2-3}\\
&\mathbb{T}_{1}=\sum_{\nu=1}^{2r}\mathbb{T}_{1,\nu},\;\quad\textup{and }\; \|\mathbb{T}_{1}\|_2 \leq 2n \max_{1\leq \nu\leq 2r}\|\mathbb{T}_{1,\nu}\|_2;\label{T-theta}\\
&\mathbb{T}_{1,\nu}=\sum_{\ell=\kappa}^{\infty}\mathbb{T}_{1,\nu,\ell}\quad(\kappa:=-\left\lfloor \log \delta^{*}\right\rfloor -1),\label{T-ell}
\end{align}}
where $\mathbb{T}_{1}$, $\mathbb{T}_{1,\nu}, \mathbb{T}_{1,\nu,\ell}$ are defined in the same way as $\mathbb{T}$, but with the insertion of the cut-off: $\boldsymbol{1}_{\mathcal{Q}_{1}}(x, y)$, $\boldsymbol{1}_{\Omega_{\nu}}(x, y), \boldsymbol{1}_{\mathcal{O}_{\nu, \ell}}(x, y)$, respectively; two others $\mathbb{T}_{2}, \mathbb{T}_{3}$ are inserted by $\boldsymbol{1}_{\mathcal{Q}_{2}}(x, y), \boldsymbol{1}_{\mathcal{Q}_{3}}(x, y)$ respectively. We note that only the decomposition in \eqref{T-ell} is infinite.

\begin{remark} The $2^{-\ell}$-decompositions avoid unnecessary operators, whereas computations based on $(2^{-p}\times 2^{-q})$-decompositions may overlap.
\end{remark}
\medskip

\noindent$\bullet$\;{\bf Step 2: Estimate $\boldsymbol{\|\mathbb{T}_{2}\|_{L^p \to L^2}, \|\mathbb{T}_{3}\|_{L^p \to L^2}.}$ }\label{step-2}We will simultaneously estimate $\|\mathbb{T}_{2}\|, \|\mathbb{T}_{3}\|$ in the whole integral domain. The key technique in this step is the choice of the Cauchy-type upper and lower bounds as in \eqref{upp-low-bound1}-\eqref{upp-low-bound}, because with this proceedure no further decomposition is needed. In particular, for each of $\theta =2,3$ the kernel of $\mathbb{T}^*_{\theta} \mathbb{T}_{\theta} $ is defined
\begin{equation*}
K_{\theta}(x,y)=\int_{\mathbb{R}}e^{i \lambda (S(z, x) - S(z, y) )}\psi (z, x) \overline{\psi} (z, y)H_{\theta}(x, y, z)dz,
\end{equation*}
where $H_{\theta}(x, y, z):=\boldsymbol{1}_{\mathcal{Q}_{\theta}} (z,x) \boldsymbol{1}_{\mathcal{Q}_{\theta}} (z,y).$ If $H_{2}(x, y, z)\ne 0$ then
$$z^{d_2} \geq \delta^{*} x^{d_1}, z^{d_2} \geq \delta^{*} y^{d_1},$$ or $$z^{d_2} \geq \delta^{*} (x+y)^{d_1}/2^{d_1+1}.$$ If $H_{3}(x, y, z)\ne 0$, then $$z^{d_2} \leq \delta_{*} x^{d_1}, z^{d_2} \leq \delta_{*} y^{d_1}.$$
This implies
$$z^{d_2} \leq \delta_{*} (x+y)^{d_1}.$$ In summary, if $H_{\theta}(x, y, z)\ne 0$ then
$$z^{d_2} \not\in [\delta_{*} (x+y)^{d_1}, \delta^{*} (x+y)^{d_1}/2^{d_1+1}].$$
Equivalently
$$z^{d_2}(x+y)^{- d_1} \not\in [\delta_{*}, \delta^{*}/2^{d_1+1}]\quad\textup{for }\; \theta=2,3.$$
Hence
\begin{equation}\label{K2,K3}
K_{\theta}(x,y)=\int_{\Omega_{(xy)}} e^{i \lambda (S(z, x) - S(z, y) )} \psi (z, x) \overline{\psi} (z, y) H_{\theta}(x, y, z) dz,
\end{equation}
where
$$\Omega_{(xy)}= \Big\{z\in (0,1): z^{d_2} (x+y)^{- d_1} \not \in [\delta_{*}, \delta^{*}/2^{d_1+1}]\Big\}.$$ In other side, setting $t= \frac{z^{d_2}}{(x+y)^{d_1}}$ we have
{\allowdisplaybreaks
\begin{align*}
S(z,x) &- S(z, y)= \sum_{\ell =j}^k a_\ell(x^{N-\ell d_1} - y^{N-\ell d_1}) z^{\ell d_2}\\
& = (x^{N-j d_1} - y^{N-j d_1}) z^{j d_2} \sum_{\ell =j}^k a_\ell \frac{(x^{N-\ell d_1} - y^{N-\ell d_1})}{(x^{N-j d_1} - y^{N-j d_1})} z^{(\ell -j) d_2}\\
&= (x^{N-j d_1} - y^{N-j d_1}) z^{j d_2} \sum_{\ell =j}^k c_\ell (\frac{z^{d_2}}{(x+y)^{d_1}})^{\ell -j}\\
&= (x^{N-j d_1} - y^{N-j d_1}) (x+y)^{j d_1} t^{j}\sum_{\ell =j}^k c_\ell t^{\ell -j},
\end{align*}}
where
\begin{equation}\label{coeff-c-ell}
c_\ell =a_\ell \frac{ (x+y)^{(\ell -j)d_1}(x^{N-\ell d_1} - y^{N-\ell d_1})}{(x^{N-j d_1} - y^{N-j d_1})}.
\end{equation}
Let $\nu_1,\ldots,\nu_{k-j}$ denote the roots of the polynomial
$$Q(t)= {\sum_{\ell =j}^k \frac{c_\ell \ell !}{(\ell-j)!} t^{\ell -j}}.$$
Then
\begin{equation}\label{nghiemnu}
{\sum_{\ell =j}^k \frac{c_\ell \ell !}{(\ell-j)!} t^{\ell -j}}= \frac{c_k k !}{(k-j)!} \prod_{p=1}^{k-j} (t- \nu_p)= c_j j ! \prod_{p=1}^{k-j} (1- \frac{t}{\nu_p}).
\end{equation}
In view of Lemma \ref{arit-ineq} we deduce that the coefficients $c_\ell$'s defined in \eqref{coeff-c-ell} are bounded uniformly respect to all positions of $x, y\in(0, 1)$, i.e.,
\begin{equation}\label{a-ell-c-ell}
4^{N}|a_\ell|\geq |c_\ell| \geq |a_\ell |/4^{N}.
\end{equation}
This follows that the Cauchy's lower and upper bounds of the absolute values of the nonzero roots of $Q(t)$ are well-determined. Hence,
\begin{equation*}
\dfrac{1}{\max\limits_{\ell\in \{j, j+1,\ldots,k\}}\Big\{1+ \dfrac{|c_\ell|\ell !}{|c_j| j! (\ell -j)!}\Big\}} \leq |\nu_s| \leq \max_{\ell\in \{j, j+1,\ldots,k\}}\Big\{1+ \dfrac{|c_\ell|\ell ! (k-j)!}{|c_k| k!(\ell -j)!}\Big\},
\end{equation*}
for all $s=1,2,\ldots,k-j.$ By \eqref{a-ell-c-ell}, we have
$$2 \delta_{*} \leq \min \Big\{|\nu_1|, |\nu_2|,\ldots,|\nu_{k-j}| \Big\}\leq \max \Big\{|\nu_1|, |\nu_2|,\ldots,|\nu_{k-j}| \Big\} \leq \dfrac{\delta^{*}}{2^{d_1+2}}.$$
Thanks to \eqref{nghiemnu} we have the following estimates for all $z \in \Omega_{(xy)}$
{\allowdisplaybreaks
\begin{align*}
\Big|\frac{\partial^{j_1}(z^{jd_2}\sum_{\ell =j}^k c_\ell (\frac{z^{d_2}}{(x+y)^{d_1}})^{\ell -j} )}{\partial z^{j_1}}\Big|&\geq \Big|\sum_{\ell =j}^k \frac{c_\ell \ell !}{(\ell-j)!} (\frac{z^{d_2}}{(x+y)^{d_1}})^{\ell -j}\Big|\\
&= \Big|c_j j! \prod_{s=1}^{k-j} (1- \frac{z^{d_2}}{(x+y)^{d_1}\nu_s}) \Big|\\
&\geq \Big|c_j j! \prod_{s=1}^{k-j}\Big(1- \Big| \frac{z^{d_2}}{(x+y)^{d_1}\nu_s}\Big| \Big) \Big|\\
& \geq |c_j j! /2^n|\gtrsim 1,
\end{align*}}
where $j_1= j d_2, k_1= k d_2.$ Using the usual van de Corput's lemma for \eqref{K2,K3}, we have
$$|K_{\theta}(x,y)| \lesssim | \lambda (x^{N-j d_1} - y^{N-j d_1})|^{-1/j_1}\lesssim \lambda^{-1/j_1}|x-y|^{-(N-j d_1)/j_1}. $$
Since
$$\Big|\dfrac{\partial^{k_1}[S(x, z)-S(y, z)]}{\partial z^{k_1}}\Big|= |a_k(x^{N-kd_1} - y^{N-kd_1})|\gtrsim|x-y|^{N-kd_1}>0,$$
we also have
$$|K_{\theta}(x,y)| \lesssim | \lambda (x^{N-kd_1} - y^{N-kd_1})|^{-1/k_1}\lesssim \lambda^{-1/k_1}|x-y|^{-(N-kd_1)/k_1}.$$
We note that 
$$ q(N-k d_1)/k_1 < 1 < q(N-j d_1)/j_1.$$
Then
{\allowdisplaybreaks
\begin{align*}
\int_{\mathbb{R}}|K_{\theta}(x,y)|^q dy&\lesssim\lambda^{-q/j_1} \int_{|x-y|>\lambda_0} |x-y|^{-q(N-j d_1)/j_1} dy\\
&\\
&+ \lambda^{-q/k_1}\int_{|x-y|\le\lambda_0}|x-y|^{-q(N-k d_1)/k_1} dy \\
&\\
&\lesssim \lambda^{-q/j_1}\lambda_0^{1-q(N-j d_1)/j_1}+ \lambda^{-q/k_1}\lambda_0^{1-q(N-k d_1)/k_1}\\
&\\
&\lesssim \lambda^{-(qd_1 + d_2)/ (N d_2)},
\end{align*}}
where 
$$\lambda_0= \lambda^{-1/N}, q = \dfrac{p}{2p-2}.$$
 Due to Lemma \ref{lemma2}, we have
$$\|\mathbb{T}_{\theta}\|_{L^p \to L^2} \lesssim \lambda^{-(qd_1 + d_2)/ (2N q d_2)}\lesssim\lambda^{-\delta/2},\quad \theta=2,3.$$
\medskip

\noindent$\bullet$\;{\bf Step 3: Estimate of $\Vert\mathbb{T}_{1}\Vert_{L^p \to L^2}$.} This is the most intricate part of the proof where we have to optimize two oscillatory integral estimates at the extreme terms $a_j$ and $a_k$. 

For $m$ fixed we start from the operator $\mathbb{T}_{1,m,\ell}$ given by
$$\mathbb{T}_{1,m,\ell} {f} (x):=\int_{\mathbb{R}} e^{i \lambda S(x,y)} \psi (x,y) \boldsymbol{1}_{\mathcal{O}_{m, \ell}} (x,y) {f} (y) dy.$$
We consider only $m=2\nu$, because the others can be done similarly. The kernel of $\mathbb{T}^*_{1,2\nu,\ell}\mathbb{T}_{1,2\nu,\ell} $ is defined
$$K_{1, 2\nu, \ell}(x,y)=\int_{\mathbb{R}} e^{i \lambda[S(z, x) - S(z, y)]} \psi (z, x) \overline{\psi} (z, y)\boldsymbol{1}_{\mathcal{O}_{2\nu, \ell}} (z,x) \boldsymbol{1}_{\mathcal{O}_{2\nu, \ell}} (z,y)dz.$$
Since $a_k\ne 0$,
$$\Big|\dfrac{d^{k_1}}{dz^{k_1}}\big[S(z, x) - S(z, y)\big]\Big|\gtrsim |x^{N-k d_1} -y^{N-k d_1}|\gtrsim|x-y|^{N-k d_1}.$$
Applying Lemma \ref{corput-lem} gives
\begin{equation}\label{esti-k-a}
|K_{1, 2\nu, \ell}(x,y)| \lesssim\lambda^{-1/k_1}|x-y|^{-(N-k d_1)/{k_1}} \quad\textup{for all }\; x\ne y.
\end{equation}
If $\boldsymbol{1}_{\mathcal{O}_{2\nu, \ell}} (z,x) \boldsymbol{1}_{\mathcal{O}_{2\nu, \ell}} (z,y)\ne 0$, then
\begin{align*}
&|z^{d_2}- \delta_{\nu}x^{d_1}| \leq 2^{-\ell+1},\\
& |z^{d_2}- \delta_{\nu}y^{d_1}|\leq 2^{-\ell+1}.
\end{align*}
We derive
$$ \delta_{\nu}x^{d_1}- \delta_{\nu}y^{d_1}| \leq 2^{-\ell+2}.$$
Having in mind that $\delta_{\nu}\in(\delta_*, \delta^*)$ and applying Lemma \ref{arit-ineq}, we have
$$|x-y|^{d_1} \leq |x^{d_1}-y^{d_1}|\leq 2^{-\ell +2}/\delta_{*}\leq 2^{-\ell +2}/\delta_{*}^{d_1},$$
Since $k_1 > q(N-  kd_1)$, we have
{\allowdisplaybreaks
\begin{align*}
\int_{\mathbb{R}} |K_{1, 2\nu,\ell}(x,y)|^q dy &= \int_{|x-y|\leq 2^{(-\ell +2)/d_1}/ \delta_{*}} |K_{1, 2\nu,\ell}(x,y)|^q dy\\[10pt]
&\leq \lambda^{-q/k_1}\int_{|x-y|\leq 2^{(-\ell +2)/d_1}/ \delta_{*}}|x-y|^{-q(N-k d_1)/k_1}dy\\[10pt]
&\lesssim \lambda^{-q/k_1}  2^{-\ell(k_1 + q (kd_1 - N) )/(k_1 d_1)}.
\end{align*}}
Combining this and Lemma \ref{lemma2} we deduce
\begin{multline}\label{esti-k}
\|\mathbb{T}_{1,2\nu,\ell}\|_{L^p\to L^2} \lesssim\lambda^{-1/(2k_1)} 2^{-\ell[ k_1 + q (kd_1 - N)]/(2q k_1  d_1 )}\\[10pt]
=\lambda^{-\delta/2}\times 2^{\frac{(k_1\delta-1)\log\lambda}{2k_1}-\frac{\ell[k_1 + q(kd_1-N) ]}{2q k_1 d_1}}.
\end{multline}
We need another estimate of $\|\mathbb{T}_{1,2\nu,\ell}\|_2$. The main idea through this section is to make a balance of the obtained estimate \eqref{esti-k} and that of $\|\mathbb{T}_{1,2\nu,\ell}\|_2$, which is the most difficult part in the proof. Obviously, the operator $\mathbb{T}_{1,2\nu,\ell}$ satisfies the support conditions and (1), (2) in Lemma \ref{aadap-corput-j}. We have to prove that the condition (4) is satisfies in this situation. If $(x, y) \in {\mathcal{O}_{2\nu, \ell}} $, then
{\allowdisplaybreaks
\begin{align*}
&\delta_{*} y^{d_1} \leq \delta_{\nu} y^{d_1} \leq x^{d_2} < (\delta_{\nu}+ \delta_{\nu +1}) y^{d_1}/ 2\leq \delta^{*} y^{d_1},\\[10pt]
&2^{-\ell} \leq |x^{d_2} - \delta_{\nu} y^{d_1}| < 2^{-\ell +1}.
\end{align*}}
This implies
$$y^{d_1}\geq \dfrac{2^{-\ell}}{2\delta^{*}},\quad x^{d_2} \geq \dfrac{2^{-\ell}\delta_{*}}{2\delta^{*}}.$$
Therefore
$$\big|x^{d_2} - \delta_{\gamma} y^{d_1}\big| \geq 2^{-\ell}\quad\textup{for }\; \gamma=1,2,\ldots, r.$$
Due to this, \eqref{factor-Q}, and the facts $a_j\ne 0, M +\sum_{\ell=1}^{r}m_{\ell}= k-j$ we deduce
{\allowdisplaybreaks
\begin{align}
|S''_{xy}(x, y)|&=y^{N-k d_1 -1}x^{jd_2-1}\prod_{\gamma=1}^{r} |x^{d_2}- \delta_\gamma y^{d_1} |^{m_\gamma}\times |Q(x^{d_2}, y^{d_1})|\notag\\
&\gtrsim2^{-\ell (N - k d_1 -1)/d_1} 2^{-\ell(j-(1/d_2))}\Big( \prod_{\gamma =1}^{r}2^{-\ell m_\gamma} \Big) 2^{-\ell M}\notag\\
&\gtrsim 2^{-\ell[(N -1)/d_1 - 1/ d_2]} \quad\textup{for }\; (x, y) \in {\mathcal{O}_{\nu, \ell}}.\label{afactor-S-x-y}
\end{align}}
So, the condition (4) of Lemma \ref{aadap-corput-j} is fulfilled. We thus have
{\allowdisplaybreaks
\begin{multline}\label{esti-j-1}
\|\mathbb{T}_{\lambda,2\nu,\ell}\|_{L^p \to L^2}\lesssim\big[(\lambda 2^{-\ell[(N-1)/d_1 - 1/ d_2]})^{{1} / {(q(\varepsilon+1))}} 2^{\frac{\ell (\varepsilon d_2 + d_1 (q\varepsilon + q-1))}{d_1d_2 q (\varepsilon+1)}} \big]^{-1/2}\\[10pt]
=\lambda^{-\delta/2} 2^{\frac{[\delta q(\varepsilon+1)-1]\log\lambda}{2q(\varepsilon+1)}+\frac{\ell[N d_2 -(\varepsilon +1)(q d_1+d_2)]}{2q d_1 d_2(\varepsilon+1)}}.
\end{multline}}
Thanks to \eqref{esti-k} and \eqref{esti-j-1} we receive
\begin{multline*}
\|\mathbb{T}_{\lambda,2\nu,\ell}\|_{L^p \to L^2}\\
\lesssim\lambda^{-\delta/2}\times\min\Big\{ 2^{\frac{[\delta q(\varepsilon+1)-1]\log\lambda}{2q(\varepsilon+1)}+\frac{\ell[N d_2 -(\varepsilon +1)(q d_1+d_2)]}{2q d_1 d_2(\varepsilon+1)}};  2^{\frac{(k_1\delta-1)\log\lambda}{2k_1}-\frac{\ell[k_1 + q(kd_1-N) ]}{2q k_1 d_1}}\Big\}.
\end{multline*}
By the assumption 
$$\dfrac{N p}{(p d_1 + (2p-2) d_2)} < k \leq\dfrac{N-1}{d_1},$$
 we deduce  $N d_2-(qd_1+d_2)>0$. Then,  there exists a number $\varepsilon >0$ such that 
$$N d_2 - (\varepsilon+1)(qd_1+d_2)> 0.$$
For some optimization below we choose
$$\lambda_1:= \dfrac{d_1\log\lambda}{ N}.$$ 
Thus
$$\frac{(k_1\delta-1)\log\lambda}{2k_1}-  \frac{\lambda_1 [k_1 +q( k d_1-N) ]}{2q k_1 d_1}=0, $$
$$\frac{\lambda_1 [N d_2 -(\varepsilon +1)(qd_1+d_2)]}{2q d_1 d_2(\varepsilon+1)} + {\frac{[\delta q(\varepsilon+1)-1]\log\lambda}{2q(\varepsilon+1)}}=0.$$
Summing over $\ell\ge \kappa$ we have
{\allowdisplaybreaks
\begin{align}
\|\mathbb{T}_{1,2\nu}\|_{L^p \to L^2} &\lesssim \sum_{\ell=\kappa}^\infty\|\mathbb{T}_{1,2\nu,\ell}\|_{L^p \to L^2}\notag\\[10pt]
&\lesssim \lambda^{-\delta/2}\Big(\sum_{\kappa\le\ell\le \lambda_1}  2^\frac{\ell[N d_2 -(\varepsilon +1)(qd_1+d_2)]}{2q d_1 d_2(\varepsilon+1)} \Big).2^{\frac{[\delta q(\varepsilon+1)-1]\log\lambda}{2q(\varepsilon+1)}}\notag\\[10pt]
&+ \lambda^{-\delta/2}\Big(\sum_{\ell>\lambda_1} 2^{\frac{-\ell[k_1 +q( k d_1-N) ]}{2q k_1 d_1}}\Big).2^{\frac{(k_1\delta-1)\log\lambda}{2k_1}} \notag\\[10pt]
& \lesssim \lambda^{-\delta/2} \Big(  2^\frac{\lambda_1 [N d_2 -(\varepsilon +1)(qd_1+d_2)]}{2q d_1 d_2(\varepsilon+1)}.2^{\frac{[\delta q(\varepsilon+1)-1]\log\lambda}{2q(\varepsilon+1)}} \notag\\[10pt]
&\hskip2cm + 2^{\frac{-\lambda_1 [k_1 +q( k d_1-N) ]}{2q k_1 d_1}}.2^{\frac{(k_1\delta-1)\log\lambda}{2k_1}} \Big)\lesssim \lambda^{-\delta/2}.\label{esti-T-1-theta}
\end{align}}
This estimate is true for every $\nu=1, 2, \ldots, r.$ Similarly, one can prove
\begin{equation}\label{esti-j2}
\|\mathbb{T}_{1,2\nu+1}\|_{L^p \to L^2} \lesssim \lambda^{-\delta/2} \quad \text{for every } \nu=0, 1,\ldots, r-1.
\end{equation}
Thanks to \eqref{T-theta}-\eqref{T-ell}, \eqref{esti-T-1-theta}-\eqref{esti-j2}, and the fact that $\kappa$ can be seen as given constant, we receive
$$\|\mathbb{T}_{1}\|_{L^p \to L^2} \leq 2N\max_{1\leq \nu\leq 2r}\|\mathbb{T}_{1,\nu}\| \lesssim \lambda^{-\delta/2}.$$
The proof for $\|\mathbb{T}_{1}\|_{L^p \to L^2}$ is complete. The inequality  \eqref{main1} is proved.

\medskip

We now prove that the rate in Theorem \ref{main-theo} is sharp (in some sense). 
 We begin with fixing the amplitude $\psi (x,y) \geq \alpha$ for all $(x,y) \in [-\beta,\beta] \times [-\beta,\beta]$ with $\alpha, \beta >0$. Let $j\le k$ be two integers. For some $a_j, \ldots , a_k\in\mathbb{R}$ with $a_ja_k\ne 0$
we now consider the phase
$$S(x, y):=\sum_{\ell=j}^{k} a_\ell y^{N-\ell d_1} x^{\ell d_2}.$$
For the such coefficients $a_{\ell}$ we put
$$A:=\sum_{\ell=j}^{k} a_\ell;\quad A^*:=\sum_{\ell=j}^{k} |a_\ell|.$$
Suppose
$$e^{iA} =:a+bi,\quad\textup{where }\; a^2+b^2=1\;\;\textup{ and }\;\;a,b\in\mathbb{R}.$$

\noindent\textbf{Case 1: $\boldsymbol{a\ne 0}$. } We first assume that $a>0$. 
Consider the function of real variable $u$
$$R(u):=\Re\Big(e^{i(u+A)}\Big).$$
Since $\Re(R(0))=a>0$,  $R(u)$ is continuous in variable $u$ and the fact that 
$$\lim_{x\to 0}\frac{(1+x)^{1+ \frac{k d_1}{N}} -1 }{x}=1+ \frac{k d_1}{N}>0,$$
we can fix an enough small positive constant $\delta$ such that
\begin{equation}
(1+\delta)^{1+ \frac{k d_1}{N}} -1 \leq (1+ \frac{k d_1}{N})(2\delta),\label{eq221}
\end{equation}
and 
\begin{equation}
\Re\Big(e^{i(u+A)}\Big)\geq \dfrac{a}{2}\;\;\textup{ for }\;\; |u|<(1+ \frac{k d_1}{N})(2\delta)A^*.\label{eq221a}
\end{equation}
For $\lambda\ne 0$ we define two functions
{\allowdisplaybreaks
\begin{align*}
&f(y)=
\begin{cases}
1\quad &\textup{ if }\;\; 1\leq |\lambda| y^N \leq 1 + \delta\\
&\\
0\quad &\textup{ otherwise;}
\end{cases}\\
&\\
&g(x)=
\begin{cases}
1\quad &\textup{ if }\;\; 1\leq |\lambda| x^{Nd_2/d_1} \leq 1 + \delta\\
&\\
0\quad &\textup{ otherwise.}
\end{cases}
\end{align*}}
Set 
$$\Omega:=\Big\{(x,y) \in  [-\beta,\beta] \times [-\beta,\beta]:\; f(y)g(x) \ne 0 \Big\}.$$ 
Considering $(x, y)\in\Omega$ and using \eqref{eq221}, we have
{\allowdisplaybreaks
\begin{align*}
\big|\lambda S(x, y) - A\big|&=\Big|\sum_{\ell=j}^{k} a_\ell\Big[\lambda y^N\Big(\frac{x^{\frac{N d_2}{d_1}}}{y^{N }}\Big)^{\frac{\ell d_1}{N}}-1\Big]\Big|\\
&\leq \sum_{\ell=j}^{k} \big|a_\ell\big| \Big|\lambda y^N\Big(\dfrac{x^{\frac{N d_2}{d_1}}}{y^{N }}\Big)^{\frac{\ell d_1}{N}} -1\Big|\leq \sum_{\ell=j}^{k}\big|a_\ell\big|\Big|(1+\delta)^{1+ \frac{\ell d_1}{N}} -1\Big|\\
&\leq \big|(1+\delta)^{1+ \frac{k d_1}{N}} -1\big|A^*\leq\big(1+ \frac{k d_1}{N}\big)(2\delta)A^*.
\end{align*}}
This implies
$$\lambda S(x, y)=A+u\quad\textup{for }\;\; |u|<\big(1+ \frac{k d_1}{N}\big)(2\delta)A^*.$$
By \eqref{eq221a} we derive that
\begin{equation}\label{chosing-c-1}
\Re\big(e^{i \lambda S(x, y)}\big)=\Re\big(e^{i(u+A)}\big)\geq \frac{a}{2}\quad\textup{for }\;\; (x,y) \in \Omega.
\end{equation}
Therefore,
{\allowdisplaybreaks
\begin{align*}
\Big|\left< \mathbb{T}_{\lambda} f, g \right>\Big|&= \Big|\int_{\mathbb{R}} \mathbb{T}_{\lambda} f(y)\overline{g(x)}dx \Big|=\Big|\int_{\mathbb{R}^2} e^{i \lambda S(x, y)} \psi (x,y) f(y)g(x)dx dy\Big|\\
&\geq \Re\left(\int_{\mathbb{R}^2} e^{i \lambda S(x, y)}\psi (x,y) f(y){g(x)}dx dy\right)\\
&= \int_{\Omega} \Re\big(e^{i \lambda S(x, y)}\big) \alpha f (y){g (x)}dx dy \\
&\geq \int_{\mathbb{R}^2} \frac{a \alpha}{2} f(y)g(x)dx dy = \frac{a\alpha}{2} \|f \|_1 \|g\|_1.
\end{align*}}
By the simple integrations for $f$ and $g$ we have
{\allowdisplaybreaks
\begin{align*}
&\|f\|_1= \int_{1/\lambda^{1/N}}^{((1+\delta)/\lambda)^{1/N}}1 dy =c_1 \lambda^{-1/N};\quad\|f\|_p=c_2 \lambda^{-1/(pN)};\\
&\|g\|_1 =c_3 \lambda^{-d_1/ (Nd_2)};\quad\|g\|_2= c_4 \lambda^{-d_1/ (2Nd_2)}.
\end{align*}}
We thus have
$$|\left< \mathbb{T}_{\lambda} f, g\right>| \geq c_5\lambda^{-(1/N + d_1/(Nd_2))}= c_5\lambda^{-(d_1+d_2)/(Nd_2)}.$$
Therefore,
\begin{equation*}
\| \mathbb{T}_{\lambda}\|_{L^p \to L^2} \geq \frac{\| \mathbb{T}_{\lambda} f \|_2}{\|f\|_p} \geq \frac{|\left< \mathbb{T}_{\lambda} f, g \right>|}{ \|f\|_p\| g \|_2}\geq c_6\lambda^{-(d_1+d_2)/(Nd_2) }\lambda^{1/(pN)} \lambda^{d_1/ (2Nd_2)}.
\end{equation*}
We deduce
$$\| \mathbb{T}_{\lambda} \|_{L^p \to L^2} \gtrsim\lambda^{-\delta/2}.$$
The case when $a <0$ can be proved in the same way as above.

\noindent\textbf{Case 2: ${b \ne 0}$. } By replacing the computations of real part $\Re(\cdot)$ with that of image one $\Im(\cdot)$, we can complete the proof in the same way as in that of Case 1.

Theorem \ref{main-theo} is proved.

\subsection{Proof of Theorem \ref{theorem-2}}
Let $(p_\theta, p_0, p_1), (q_{\theta}, q_0, q_1)$ be two triple-tubes of real numbers, which satisfy the identities:
\begin{align}
&\frac{1}{p_\theta} =\frac{1 - \theta}{p_0} + \frac{\theta}{p_1}\notag\\
&\frac{1}{q_\theta} =\frac{1 - \theta}{q_0} + \frac{\theta}{q_1}.\label{p-theta}
\end{align}
We recall a well-known theorem in functional analysis.
\begin{theorem}[Riesz-Thorin interpolation theorem]Suppose $1 \leq p_0 , q_0 , p_1 , q_1 \leq \infty$. Let
$$T : L^{p_0}(\mathbb{R}) + L^{p_1}(\mathbb{R}) \longrightarrow L^{q_0}(\mathbb{R}) + L^{q_1}(\mathbb{R})$$
be a linear operator that boundedly maps $L^{p_0}(\mathbb{R})$ into $L^{q_0}(\mathbb{R})$, and also $L^{p_1}(\mathbb{R})$ into $L^{q_1}(\mathbb{R})$. For $0 < \theta < 1$ let $p_\theta, q_\theta$ be defined as in \eqref{p-theta}. Then $T$ boundedly maps $L^{p_\theta}(\mathbb{R})$ into $L^{q_\theta}(\mathbb{R})$, and it satisfies the operator norm estimate
$$\|T\|_{L^{p_\theta} \to L^{q_\theta}} \leq \|T\|^{1-\theta}_{L^{p_0} \to L^{q_0}} \|T\|^{\theta}_{L^{p_1} \to L^{q_1}}.$$
\end{theorem}

By invoking this theorem we shall prove Theorem \ref{theorem-2}. From the definition of the operator $\mathbb{T}_\lambda$ we have
\begin{align}\label{eq2.1}
\| \mathbb{T}_\lambda\|_{L^1 \to L^\infty}\lesssim 1.
\end{align}
Consider two numbers $\theta$ and $p_0$ as follows
$$\theta =\frac{2}{p'};\quad p_0= \frac{\theta}{\frac{1}{p} +\theta -1} = \frac{2p}{p' + 2p - p p'}.$$
This follows
$$\frac{1}{p} =\frac{1 - \theta}{1} + \frac{\theta}{p_0},\quad \frac{1}{p'} =\frac{1 - \theta}{\infty} + \frac{\theta}{2}.$$
From the hypothesis
$$j < \frac{N p}{p d_1 + (p-1) p' d_2} < k,$$ we have
$$j < \frac{N p_0}{p_0 d_1 + (2p_0-2) d_2} < k.$$
In view of Theorem 1.1 we obtain
\begin{align}\label{eq2.2}
\| \mathbb{T}_\lambda\|_{L^{p_0} \to L^2}\lesssim |\lambda|^{-\delta_0/2},
\end{align}
where
$$\delta_0 = \frac{q d_1 + d_2 }{N q d_2 },\quad q= \frac{p_0}{2p_0-2}.$$
Using \eqref{eq2.1}, \eqref{eq2.2} and Riesz-Thorin interpolation theorem, we deduce
$$\|T\|_{L^{p} \to L^{p'}} \leq \|T\|^{1-\theta}_{L^{1} \to L^{\infty}} \|T\|^{\theta}_{L^{p_0} \to L^{2}}.$$
Therefore,
$$\|T\|_{L^{p} \to L^{p'}} \lesssim |\lambda|^{-\delta_0 \theta/2}.$$
Theorem \ref{theorem-2} is proved.
\bigskip

We shall prove the sharp rate. Indeed, for the functions constructed in the proof of Theorem \ref{main-theo}, we have
\begin{align*}
\| \mathbb{T}_{\lambda}\|_{L^p \to L^{p'}} \geq \frac{\| \mathbb{T}_{\lambda} f \|_{p'}}{\|f\|_p} \geq \frac{|\left< \mathbb{T}_{\lambda} f, g \right>|}{ \|f\|_p\| g \|_{p''}}
\end{align*}
where $\frac{1}{p'} + \frac{1}{p''}=1$.
By simple integrations for $f$ and $g$ we have
\begin{align*}
&\|f\|_1= \int_{1/\lambda^{1/N}}^{((1+\delta)/\lambda)^{1/N}}1 dy =c_1 \lambda^{-1/N};\quad \|f\|_p=c_2 \lambda^{-1/(pN)};\\
&\|g\|_1 =c_3 \lambda^{-d_1/ (Nd_2)};\quad\|g\|_{p''}= c_4 \lambda^{-d_1/ (Nd_2 p'')}.
\end{align*}
We thus have
$$|\left< \mathbb{T}_{\lambda} f, g\right>| \geq c_5\lambda^{-(1/N + d_1/(Nd_2))}= c_5\lambda^{-(d_1+d_2)/(Nd_2)}.$$
Hence
\begin{equation*}
\| \mathbb{T}_{\lambda}\|_{L^p \to L^{p'}}\gtrsim \lambda^{-1/N + 1/(pN)} \lambda^{- d_1/ (Nd_2) - d_1/ (Nd_2 p'')}= \lambda^{-(p-1)/(pN)} \lambda^{- d_1/ (Nd_2 p') }
\end{equation*}
We deduce $\| \mathbb{T}_{\lambda} \|_{L^p \to L^{p'}} \gtrsim\lambda^{-\delta/2}.$ The sharpness of the rate is proved.
\bigskip

\section{Some discussions}\label{concluding}
The approach of this paper yields sharp norm decay rates for a class of nonsmooth phase functions, as well as for phases whose differentiability in $x$ and $y$ is asymmetric. In Steps 2 and 3, the norm decay rates are derived from estimates of $\mathbb{T}_{\lambda}^*\mathbb{T}_{\lambda}$ alone; no estimate of $\mathbb{T}_{\lambda}\mathbb{T}_{\lambda}^*$ is needed (or vice versa for the alternative way of estimate). This is why the almost orthogonal theorem is not used here. Our method thus supports the remark of Ma \cite{shengming} that the Cotlar-Stein lemma is not indispensable in this area, at least for the class \eqref{S-x-d-y}. Two ingredients are essential. First, the decompositions \eqref{decom-2}-\eqref{T-ell} and the Cauchy-type bounds \eqref{upp-low-bound1}-\eqref{upp-low-bound} allow $\mathbb{T}_2, \mathbb{T}_3$ to be estimated directly. Second, the estimate of $\mathbb{T}_1$ requires a further $2^{\ell}$-decomposition (they are $\mathbb{T}_{1,\nu}, \mathbb{T}_{1,\nu,\ell}$), which are concentrated along the zero curves of $\partial^2S/\partial x\partial y$. For this situation, Lemma \ref{aadap-corput-j} is applied on each piece $\mathcal{O}_{2\nu, \ell}$ given in \eqref{decom-4a}-\eqref{decom-4b}. The free parameter $\varepsilon$ in Lemma \ref{aadap-corput-j} gives some freedom in the exponent of $\lambda$ and is used to balance the estimates \eqref{esti-k} and \eqref{esti-j-1}. Moreover, Lemma \ref{aadap-corput-j} requires no upper bound on $|\partial^2S/\partial x\partial y|$, so it remains applicable to nonsmooth phases.  Finally, the approach allows the different smoothness of $S(x, y)$ in $x$ and in $y$, which may be of interest for further study.

Developing this direction, real-valued Puiseux series phases of two variables may be of interest, because the approach of this paper appears to apply to such phases. We therefore propose the following problems for further study.
\bigskip

\noindent\textbf{Studied Problem 1. }Let
\begin{equation}\label{puiseux}
S(x,y)=\sum_{j=0}^{n}P_j(x)y^j
\end{equation}
be a monic polynomial of degree $n>0$ in $y$ whose coefficients $P_j(x)$ are fractional Puiseux series given of the form
$$P_j(x)=\sum_{\ell=0}^{\infty}a_{j\ell}x^{\frac{\ell}{N}}\quad\textup{with }\; P_n(x)=1.$$
By the Newton-Puiseux theorem one has a factorization
\begin{equation}\label{factor-puiseux}
S(x,y)=\prod_{j=1}^{n}(y-Q_{j}(x)),
\end{equation}
where \textit{the roots }$Q_{j}(x)$ are also fractional Puiseux series (see \cite{cohn}). We see that the phase $S(x, y)$  is a nonsmooth function. In the same time, the role of the differentiability of variables $x$ and $y$ is  asymmetric. By the factorization \eqref{factor-puiseux}, the phase is in the case of the approach to the norm decay rate of $\mathbb{T}_{\lambda}$ as we expect. On the other hand, the importance of the function $S(x, y)$ given by \eqref{puiseux} is that it is a central issue in the Newton-Puiseux theorem in the theory of algebraic geometry.
\bigskip

\noindent\textbf{Studied Problem 2. }Let $a, b, M, N$ be four integers with $M>0, N>0$. Consider the following real-valued  phase function
\begin{equation}\label{puiseux-series}
S(x,y)=\sum_{(p, q)\ge(a, b)}a_{pq}x^{\frac{p}{M}}y^{\frac{q}{N}}\quad\textup{where }\;\; a_{pq}\in\mathbb{R},
\end{equation}
which is a Puiseux series of two variables.
\bigskip

\noindent\textbf{Studied Problem 3. }Let $f(x)$ be a piecewisely monotone function of the variable $x,$ which is increased and/or decreased in at most a finite times. For three positive reals $d_1, d_2 , N\geq 1, d_2 \in \mathbb{N}$, consider the real-valued  phase function of the form
\begin{equation}\label{S-x-d-y-s}
S(x, y):=\sum_{\ell=j}^{k} a_\ell |f(x)|^{N-\ell d_1}|y|^{\ell d_2},
\end{equation}
where
$$j, k \in \mathbb{N},\;\; 1\leq j \leq k \leq  (N-1)/d_1 \;\;\textit{ and }\;\; a_ja_k\ne 0.$$
We will get back these issues in forthcomming works.
\bigskip

\noindent\textbf{Acknowledgements. } 
The corresponding author would like to sinserely thank professor D. H. Phong for his encouraging and donation of printed papers \cite{phong-stein92,phong-stein94,phong-stein97}. Actually, results in the corresponding author research group about Fourier oscillatory integrals are inspired from the above-mentioned donated papers.\\
 This research  of Vu Nhat Huy is funded  by the Vietnam National Foundation for Science and Technology Development (NAFOSTED), under grant number 101.02-2025.08.
\bigskip

\noindent{\bf Funding } Open Access funding enabled and organized by NAFOSTED under grant number 101.02-2025.08.
\bigskip

\noindent{\bf Data availability } Data sharing not applicable to this article as no datasets were generated or analysed during
the current study.
\bigskip

\noindent{\bf Competing interest }The authors declare no competing interests.
\bigskip

% \noindent{\bf Open Access } This article is licensed under a Creative Commons Attribution 4.0 InternationalLicense, which permits use, sharing, adaptation, distribution and reproduction in any medium or format, as long as you give appropriate credit to the original author(s) and the source, provide a link to the Creative Commons licence, and indicate if changes were made. The images or other third party material in this article are included in the article’s Creative Commons licence, unless indicated otherwise in a credit line to the material. If material is not included in the article’s Creative Commons licence and your intended use is not permitted by statutory regulation or exceeds the permitted use, you will need to obtain permission directly from the copyright holder. To view a copy of this licence, visit http://creativecommons.org/licenses/by/4.0/.
% \bigskip
 
\bibliographystyle{amsplain}

\end{document}